\documentclass[11pt,a4paper]{article}
\usepackage[margin=0.85in,top=0.75in,bottom=0.75in]{geometry}
\usepackage{amsmath,amssymb,amsthm}
\usepackage{tikz}
\usepackage[hidelinks]{hyperref}
\usepackage[font=small,skip=4pt]{caption}
\usetikzlibrary{arrows.meta,positioning,decorations.pathreplacing,calc}

\newtheorem{theorem}{Theorem}
\newtheorem{lemma}[theorem]{Lemma}
\newtheorem{observation}[theorem]{Observation}
\newtheorem{fact}[theorem]{Fact}
\newtheorem{claim}{Claim}
\theoremstyle{definition}
\newtheorem{definition}[theorem]{Definition}
\newtheorem{example}[theorem]{Example}

\newcommand{\FIN}{\mathrm{FIN}}
\newcommand{\supp}{\operatorname{supp}}
\definecolor{core}{RGB}{46,103,156}
\definecolor{pad}{RGB}{45,132,101}
\definecolor{accent}{RGB}{194,114,35}

\newif\ifshowvalidation
\ifdefined\hideleanvalidation\showvalidationfalse\else\showvalidationtrue\fi
\newcommand{\leanrevision}{84aa5401ad76d37eef2a552e4af660448b3a0345}
\newcommand{\leanmark}[3]{\ifshowvalidation
  \marginpar{\centering\scriptsize\sffamily\bfseries
    \href{https://github.com/janhubicka/lean-gowers/blob/\leanrevision/Gowers/#1}
      {\textcolor{#2}{#3}}}\fi}
\newcommand{\leanchecked}[1]{\leanmark{#1}{green!50!black}{$\checkmark$ Lean}}

\title{A combinatorial proof of Gowers's $\FIN_k$ theorem}
\author{Jan Hubi\v{c}ka\\[2pt]
  \small Department of Applied Mathematics, Charles University, Prague\\
  \small\texttt{hubicka@kam.mff.cuni.cz}}
\date{}
\hypersetup{pdftitle={A combinatorial proof of Gowers's FIN-k theorem},
  pdfauthor={Jan Hubi\v{c}ka}}

\begin{document}
\maketitle

\begin{abstract}
We adapt Baumgartner's proof of Hindman's theorem to give a short,
self-contained combinatorial proof of Gowers's $\FIN_k$ theorem.
The proof uses neither ultrafilters nor a finite Ramsey theorem for $\FIN_k$.
\end{abstract}

\section{Introduction}

Motivated by the oscillation stability of Lipschitz functions on the unit
sphere of~$c_0$, Gowers~\cite{gowers} proved in 1992 a generalization of
Hindman's theorem~\cite{hindman} to finitely supported functions into
$\{0,1,\dots,k\}$. The standard proof uses idempotent ultrafilters linked
by the tetris operation. See Todor\v{c}evi\'c~\cite[Theorem~2.22]{todorcevic}.

Baumgartner's three-page proof of Hindman's theorem~\cite{baumgartner}
uses largeness and a pairing argument (see also~\cite{towsner}).
Todor\v{c}evi\'c~\cite[p.~91]{todorcevic} asks for a similar
combinatorial forcing proof of Gowers's pigeonhole principle.
Our proof uses no finite Ramsey theorem for $\FIN_k$
(cf.~\cite{tyros,ojeda}).

We follow the notation of Todor\v{c}evi\'c~\cite{todorcevic}.
For a finitely supported function
$x\colon\mathbb N\to\mathbb N$, write
$\supp(x)=\{n\in\mathbb N:x(n)\ne0\}$ and
$\|x\|_\infty=\max_{n\in\mathbb N}x(n)$.
For $k\ge1$ put
\[
  \FIN_k=\{x\colon\mathbb N\to\{0,\ldots,k\}:
            \supp(x)\text{ is finite and }\|x\|_\infty=k\}.
\]
The \emph{tetris operation} $T$ is defined by
$T(x)(n)=\max\{x(n)-1,0\}$, and $T^{(i)}$ denotes its $i$-fold
iterate, with $T^{(0)}$ the identity.

For nonzero finitely supported functions $x,y$, write $x<y$ if
$\max\supp(x)<\min\supp(y)$. An infinite \emph{block sequence} in
$\FIN_k$ is a sequence $B=(b_n)_{n\in\mathbb N}$ of members of $\FIN_k$
with $b_0<b_1<\cdots$. Let $\FIN_k^{[\infty]}$ denote the set of all
such sequences. The \emph{combinatorial subspace} $\langle B\rangle$
consists of all pointwise sums of the form
\[
 T^{(i_0)}(b_{n_0})+\cdots+T^{(i_s)}(b_{n_s}),
 \qquad n_0<\cdots<n_s,\quad
 0\le i_t<k,\quad \min_{0\le t\le s}i_t=0.
\]
Thus at least one summand is an \emph{unreduced} block, and every
such sum has norm $k$.
For $B,C\in\FIN_k^{[\infty]}$ write $C\le B$ if every term of $C$
belongs to $\langle B\rangle$, and call $C$ a \emph{block subsequence}
of $B$.

\begin{theorem}[Gowers~\cite{gowers}]\label{thm:gowers}\leanchecked{Exact.lean\#L578}
For every integer $k\ge 1$, every finite colouring of $\FIN_k$, and
every $B_0\in\FIN_k^{[\infty]}$, there exists $Y\le B_0$ such that
$\langle Y\rangle$ is monochromatic.
\end{theorem}

Applying Theorem~\ref{thm:gowers} to the canonical unit basis
$E=(e_n)_{n\in\mathbb N}\in\FIN_k^{[\infty]}$ ($\supp(e_n)=\{n\}$, $e_n(n)=k$, so
$\langle E\rangle=\FIN_k$) yields a monochromatic combinatorial subspace for any
finite colouring of $\FIN_k$.

The difficulty in adapting Baumgartner's argument is that a sum
of norm $k$ need not end with a summand of norm $k$. We arrange
that everything after the last such summand can be discarded
without changing the colour. The same idea, applied to a second
colouring, handles the reduced terms that precede it.

\section{Preliminaries}

As usual in set theory, we identify each nonnegative integer $r$ with
the set $\{0,\ldots,r-1\}$.

For $i\ge1$ and $j\ge0$ write $\FIN_{[i,j]}=\bigcup_{l=i}^j\FIN_l$,
with the empty union understood when $i>j$. Write $0$ for the
zero function and put $S_k=\FIN_{[1,k]}\cup\{0\}$. We also put
$0<y$ for $y\ne0$. Whenever $\supp(x)\cap\supp(y)=\emptyset$,
the pointwise sum $x+y$ satisfies
$\|x+y\|_\infty=\max(\|x\|_\infty,\|y\|_\infty)$.
Note that $T^{(k)}(x)=0$ for every $x\in S_k$.

Given $B=(b_n)_{n\in\mathbb N}\in\FIN_k^{[\infty]}$ and
$\lambda\in S_k$, define the block substitution
\[
  B(\lambda)=\sum_{n\in\supp(\lambda)} T^{(k-\lambda(n))}(b_n),
\]
with $B(0)=0$. Write $\langle B\rangle_j$ for the set of sums
generated by $B$ of norm $j$, including $\langle B\rangle_0=\{0\}$.
Thus
\[
 \langle B\rangle_j=\{B(\lambda):\lambda\in\FIN_j\}
 \quad(1\le j\le k),\qquad
 \langle B\rangle_{[i,j]}=\bigcup_{r=i}^j\langle B\rangle_r
 \quad(0\le i,j\le k).
\]
Again, the union is empty when $i>j$. We have
$\langle B\rangle=\langle B\rangle_k$. Write
$S(B)=\langle B\rangle_{[0,k]}$ (all finite sums of distinct
blocks, each possibly reduced, including the empty sum) and
$V(B)=\langle B\rangle_{[1,k-1]}$ (all nonzero sums in which
every block is reduced at least once).
We use the same notation for finite block sequences, allowing only
indices of the given sequence. In particular the empty sequence
generates only $0$.

A \emph{tail} of an infinite block sequence $B=(b_n)_{n\in\mathbb N}$
is a sequence $(b_n)_{n\ge m}$ for some $m\in\mathbb N$.
We say that a tail $P=(b_n)_{n\ge m}$ of $B$ is \emph{above}
a finite set $F\subseteq S_k$ if
\[
  (\forall a\in F)(\forall n\ge m)\quad a<b_n.
\]
Likewise, a vector $x$ is above $F$ if $(\forall a\in F)\ a<x$.
Write $C\le^* B$ if some tail of $C$ is a block subsequence of $B$.

Every block subspace $\langle B\rangle$ is canonically isomorphic to
$\FIN_k$ via the block substitution $B(\cdot)$. The same map
identifies all lower levels, preserves and reflects block order,
and preserves disjoint-support sums. Indeed, the coefficient $\lambda(n)$
can be read off at any coordinate where $b_n$ takes the value $k$.
Substitution composes, so $C\le B$ implies $\langle C\rangle_j\subseteq\langle B\rangle_j$ for every $j$.
In particular, two ordered sums use successive sets of generator
indices. Hence their sum is again generated by $B$. Also, if
$C\le B$, some tail of $C$ is a block subsequence of any
prescribed tail of $B$.

For $k>1$ put $T(B)=(T(b_n))_{n\in\mathbb N}$. Then
$\langle T(B)\rangle_j=\langle B\rangle_j$ for $0\le j<k$.
The following observation lets us apply the induction hypothesis
to the smaller alphabet.

\begin{observation}\label{obs:canonical}\leanchecked{BlockGeometry.lean\#L430}
If $k>1$ and $L\le T(B)$, there is a $C\le B$ with $T(C)=L$.
\end{observation}
Lift each expression for a term of $L$ by replacing $T(b_n)$ with $b_n$.
The resulting terms remain in block order.

\section{Large sets and shift-colourings}

Call $X\subseteq\FIN_k$ \emph{large in $B$} if
\[
  (\forall C\in\FIN_k^{[\infty]})
  [C\le B\longrightarrow X\cap\langle C\rangle\ne\emptyset].
\]
We use the following three easy facts.

\begin{fact}\label{fact:large-tail}\leanchecked{PaperStatements.lean\#L18}
If $X$ is large in $B$ and $C\le^* B$, then $X$ is large in $C$.
\end{fact}

\begin{fact}\label{fact:large-above}\leanchecked{PaperStatements.lean\#L34}
If $X$ is large in $B$, then for every $a\in S_k$ the set
$\{x\in X:a<x\}$ is large in $B$.
\end{fact}

\begin{fact}\label{fact:large-partition}\leanchecked{PaperStatements.lean\#L42}
If $X=\bigcup_{i<r}X_i$ is large in $B$, then some $X_i$
is large in some $C\le B$.
\end{fact}

For the remainder of the proof fix an integer $r\ge1$ and a
colouring $\chi\colon\FIN_k\to r$. When choosing a new
block $x$ we want to prescribe $\chi(a+x)$ simultaneously for all
sums $a$ of earlier blocks and their reductions, including $a=0$.

\begin{definition}\label{def:large}
For $S\subseteq S_k$, a function $f\colon S\to r$ and finite $F\subseteq S$, put
\[
 X_F(f)=\{x\in\FIN_k:(\forall a\in F)[a<x\ \&\ \chi(a+x)=f(a)]\}.
\]
We call $f$ a \emph{large shift-colouring in $B$} if $X_F(f)$ is
large in $B$ for every finite $F\subseteq S$.
\end{definition}

\begin{lemma}\label{lem:large-profile}\leanchecked{PaperStatements.lean\#L71}
For every $B_0\in\FIN_k^{[\infty]}$ there are $B_1\le B_0$ and
a large shift-colouring $f\colon S_k\to r$ in $B_1$.
\end{lemma}
\begin{proof}
Enumerate $S_k$ as $(a_n)_{n\in\mathbb N}$. We construct
$(P_n)_{n\in\mathbb N}$ and $(X_n)_{n\in\mathbb N}$ by induction.
Start with $P_0=B_0$ and $X_0=\FIN_k$. Given $X_n$ large in $P_n$, by Fact~\ref{fact:large-above}
its members $x>a_n$ form a large set. Partition this set according
to $\chi(a_n+x)$. By Fact~\ref{fact:large-partition} choose a part
$X_{n+1}$ large in some $P_{n+1}\le P_n$ and let $f(a_n)$ be its colour.

Choose $q_n\in\langle P_n\rangle$ successively in block order.
Then $B_1=(q_n)_{n\in\mathbb N}\le B_0$ and $B_1\le^*P_n$ for every $n$.
For any finite $F\subseteq S_k$, take $n$ with
$F\subseteq\{a_0,\ldots,a_{n-1}\}$. Since the $X_i$ are nested,
$X_F(f)$ contains $X_n$, which is large in $B_1$ by Fact~\ref{fact:large-tail}.
\end{proof}

\section{Insensitivity to lower-level extensions}

For $k>1$ we use the induction hypothesis to make both the original
colouring and a large shift-colouring invariant under appending
nonzero terms of smaller norm. For $k=1$ no such refinement is needed.

\begin{figure}[!ht]
\centering
\begin{tikzpicture}[x=0.48cm,y=0.46cm,>=Stealth,font=\small]
  \begin{scope}
    \draw[black!18] (0,0) grid (5,2);
    \fill[core!30,draw=core!85!black,thick] (0,0) rectangle (1,2);
    \fill[pad!30,draw=pad!85!black,thick] (3,0) rectangle (4,1);
    \draw[thick,->] (-0.15,0) -- (5.3,0);
    \node[below,font=\footnotesize,align=center] at (2.5,-0.25)
      {$b_0+T(b_1)$\\trailing $1$};
  \end{scope}
  \begin{scope}[shift={(8.2,0)}]
    \draw[black!18] (0,0) grid (5,2);
    \fill[accent!30,draw=accent!85!black,thick] (0,0) rectangle (1,1);
    \fill[core!30,draw=core!85!black,thick] (3,0) rectangle (4,2);
    \draw[thick,->] (-0.15,0) -- (5.3,0);
    \node[below,font=\footnotesize,align=center] at (2.5,-0.25)
      {$T(b_0)+b_1$\\leading $1$};
  \end{scope}
  \draw[->,thick] (14.5,1.0) -- node[above,font=\scriptsize]{forces}(17,1.0);
  \begin{scope}[shift={(18,0)}]
    \draw[black!18] (0,0) grid (5,2);
    \fill[accent!30,draw=accent!85!black,thick] (0,0) rectangle (1,1);
    \fill[core!30,draw=core!85!black,thick] (2,0) rectangle (3,2);
    \fill[pad!30,draw=pad!85!black,thick] (4,0) rectangle (5,1);
    \draw[thick,->] (-0.15,0) -- (5.3,0);
    \node[below,font=\footnotesize,align=center] at (2.5,-0.25)
      {one possible\\generator};
  \end{scope}
\end{tikzpicture}
\caption{A common monochromatic subspace must have a $1$ before
the first $2$ and after the last $2$ in every generator.}
\label{fig:ruler}
\end{figure}
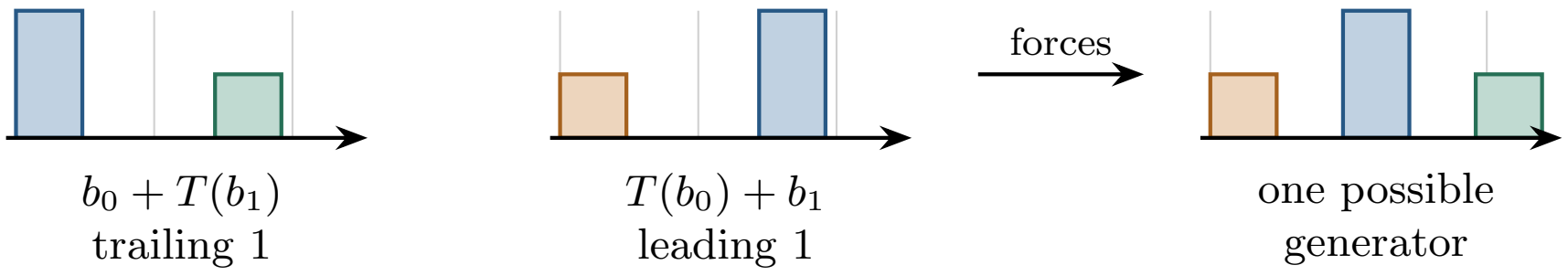

\begin{example}\label{ex:ruler}
Colour $y\in\FIN_2$ by whether a $1$ occurs after its last $2$, and
also by whether a $1$ occurs before its first $2$. For every block
sequence $B$ in $\FIN_2$, the sum $b_0+T(b_1)$ forces the first answer
to be yes, while $T(b_0)+b_1$ forces the second answer to be yes.
Thus in a subspace monochromatic for both colourings, every generator has
a $1$ before its first $2$ and after its last $2$
(Figure~\ref{fig:ruler}). The interior of the generator is unrestricted
by these two tests. In the proof below, trailing terms are handled
by appending a lower-rank block; preceding terms are handled by
changing the shift-colouring.
\end{example}

\begin{lemma}\label{lem:tails}\leanchecked{Exact.lean\#L104}
Suppose that $k>1$ and Theorem~\ref{thm:gowers} holds for $k-1$.
For every finite colouring $\chi'$ of $S_k$ and every
$B_1\in\FIN_k^{[\infty]}$ there is $C\le B_1$ such that for each
$a\in S(C)$ the colouring $z\mapsto \chi'(a+z)$ is constant on
$\{z\in\langle T(C)\rangle:a<z\}$.
\end{lemma}
\begin{proof}
We construct $C=(c_n)_{n\in\mathbb N}$ and a sequence
$(P_n)_{n\in\mathbb N}$ of infinite block sequences by induction.
Put $P_0=B_1$. At stage $n$ we have chosen
$c_0<\cdots<c_{n-1}$ and $P_n$ above them.
Colour $z\in\langle T(P_n)\rangle$ by the tuple
$(\chi'(a+z):a\in S((c_i)_{i<n}))$.
Extend this finite colouring arbitrarily to $\FIN_{k-1}$.
Apply the $\FIN_{k-1}$ version of Theorem~\ref{thm:gowers} and use
Observation~\ref{obs:canonical} to obtain $Q_n\le P_n$ such that
$\langle T(Q_n)\rangle$ is monochromatic.
Take $c_n$ to be the first term of $Q_n$ and $P_{n+1}$ its remaining tail.
\end{proof}

\begin{samepage}
\begin{lemma}\label{lem:lower}\leanchecked{Exact.lean\#L601}
Suppose that $k>1$ and Theorem~\ref{thm:gowers} holds for $k-1$.
Given a large shift-colouring $f\colon S_k\to r$ in $B_1$, there
are $B\le B_1$ and a large shift-colouring $h\colon S(B)\to r$
in $B$ satisfying the following two conditions.

\begin{enumerate}
\item \emph{Insensitivity of $\chi$}: $(\forall a\in\langle B\rangle)(\forall v\in V(B))
 [a<v\longrightarrow \chi(a+v)=\chi(a)]$.
\item \emph{Insensitivity of $h$}: $(\forall a\in S(B))(\forall v\in V(B))
 [a<v\longrightarrow h(a+v)=h(a)]$.
\end{enumerate}
\end{lemma}
\end{samepage}
\begin{proof}
The conclusion of Lemma~\ref{lem:tails} is preserved on passing
to a block subsequence. Apply the lemma first to $f$ and then to an
arbitrary extension of $\chi$ to $S_k$ to obtain $C=(c_n)_{n\in\mathbb N}\le B_1$.
Put
\[
 b_n=u_n+z_n,\qquad u_n=c_{2n},\qquad z_n=T(c_{2n+1}),
 \qquad B=(b_n)_{n\in\mathbb N}.
\]
Thus $B\le C$.

\begin{figure}[!ht]
\centering
\begin{tikzpicture}[x=0.80cm,y=0.52cm,>=Stealth,font=\small]
  \draw[densely dotted,core!70,thick] (-0.3,3.0) -- (14.4,3.0);
  \draw[dashed,pad!85!black,thick]   (-0.3,2.0) -- (14.4,2.0);
  \node[left,font=\footnotesize,text=core!85!black] at (-0.35,3.0) {$k$};
  \node[left,font=\footnotesize,text=pad!85!black]  at (-0.35,2.0) {$k{-}1$};
  \node[left,font=\footnotesize,text=black!60]      at (-0.35,0.0) {$0$};
  \draw[thick] (-0.3,0) -- (-0.3,3.45);
  \fill[black!10,draw=black!65,thick]
    (0.1,0) -- (0.1,1.0) -- (0.6,1.0) -- (0.6,2.0) -- (1.1,2.0) -- (1.1,1.0) -- (1.5,1.0) -- (1.5,0) -- cycle;
  \node[font=\small] at (0.8,0.5) {};
  \fill[black!8,draw=black!60,thick]
    (1.9,0) -- (1.9,1.0) -- (2.4,1.0) -- (2.4,3.0) -- (2.9,3.0) -- (2.9,2.0) -- (3.5,2.0) -- (3.5,1.0) -- (4.1,1.0) -- (4.1,0) -- cycle;
  \node[font=\footnotesize,align=center] at (3.0,0.48) {prefix};
  \fill[core!24,draw=core!85!black,thick]
    (4.5,0) -- (4.5,2.0) -- (5.0,2.0) -- (5.0,3.0) -- (5.6,3.0) -- (5.6,1.0) -- (6.0,1.0) -- (6.0,3.0) -- (6.5,3.0) -- (6.5,0) -- cycle;
  \node[font=\small,text=core!50!black] at (5.5,0.55) {$u_n$};
  \draw[densely dashdotted,black!50] (6.75,-0.2) -- (6.75,3.45);
  \fill[pad!30,draw=pad!85!black,thick]
    (7.0,0) -- (7.0,1.0) -- (7.4,1.0) -- (7.4,2.0) -- (8.1,2.0) -- (8.1,1.0) -- (8.5,1.0) -- (8.5,2.0) -- (8.9,2.0) -- (8.9,0) -- cycle;
  \node[font=\small,text=pad!45!black] at (7.95,0.55) {$z_n$};
  \fill[pad!13,draw=pad!75!black,thick]
    (9.3,0) -- (9.3,1.0) -- (10.0,1.0) -- (10.0,2.0) -- (10.4,2.0) -- (10.4,1.0) -- (11.1,1.0) -- (11.1,0) -- cycle;
  \node[font=\small,text=pad!45!black] at (10.2,0.48) {$w$};
  \fill[accent!16,draw=accent!85!black,thick,densely dashed]
    (11.6,0) -- (11.6,1.0) -- (12.2,1.0) -- (12.2,2.0) -- (12.9,2.0) -- (12.9,1.0) -- (13.6,1.0) -- (13.6,0) -- cycle;
  \node[font=\small,text=accent!65!black] at (12.6,0.48) {$v$};
  \draw[thick,->] (-0.3,0) -- (14.5,0) node[right,font=\footnotesize]{$\mathbb N$};
  \draw[decorate,decoration={brace,amplitude=5pt},thick,core!75!black]
    (4.5,3.25) -- node[above=5pt,font=\footnotesize,text=black]
    {last unreduced block $b_n = u_n + z_n$ of $x$} (8.9,3.25);
  \node[above,font=\scriptsize,text=pad!80!black] at (11.55,2.08)
    {$\|\cdot\|_\infty \le k{-}1$};
  \draw[decorate,decoration={brace,mirror,amplitude=5pt},thick]
    (0.1,-0.22) -- node[below=5pt,font=\footnotesize]
    {$p\in\langle C\rangle$} (6.5,-0.22);
  \draw[decorate,decoration={brace,mirror,amplitude=5pt},thick,pad!85!black]
    (7.0,-0.22) -- node[below=5pt,font=\footnotesize,text=pad!80!black]
    {$z_n + w \in \langle T(C)\rangle$} (11.1,-0.22);
  \draw[decorate,decoration={brace,mirror,amplitude=5pt},thick,accent!85!black]
    (7.0,-1.45) -- node[below=5pt,font=\footnotesize,text=accent!80!black]
    {$z_n + w + v \in \langle T(C)\rangle$} (13.6,-1.45);
\end{tikzpicture}
\caption{Proving the insensitivity of $\chi$.}
\label{fig:suffix}
\end{figure}
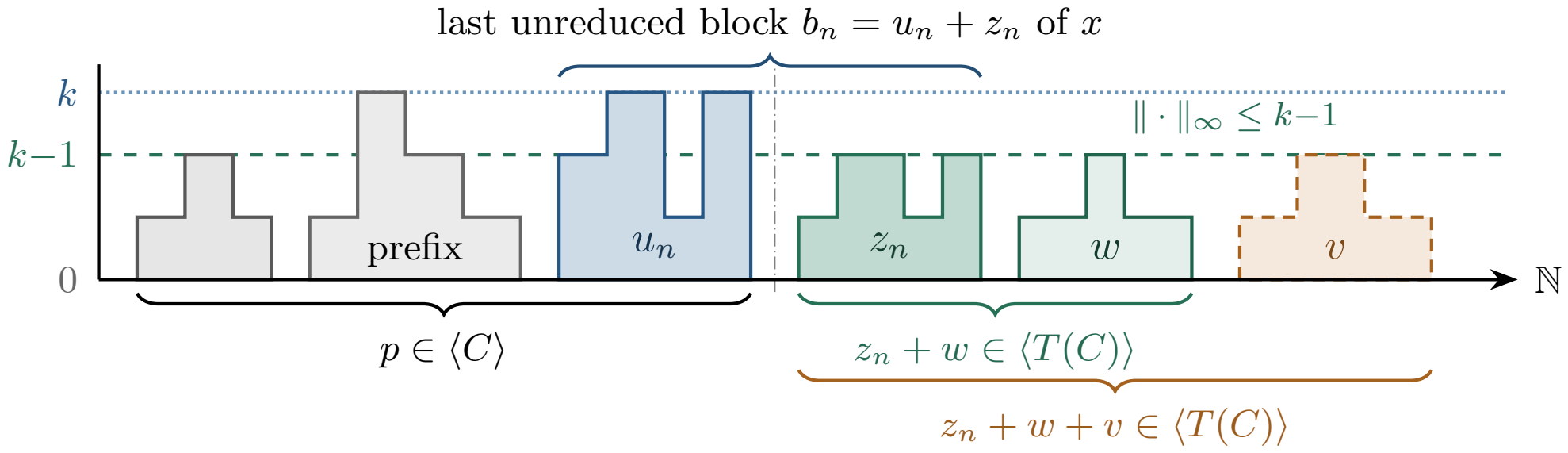

\emph{The original colouring.}
Given $x\in\langle B\rangle$ and $v\in V(B)$ with $x<v$, split $x$
inside its last unreduced block $b_n$ (Figure~\ref{fig:suffix}).
Write $x=p+z_n+w$, where $p$ ends with $u_n$ and $w$ consists
of the subsequent reduced terms. Then $p\in\langle C\rangle$ and,
since $z_n$ has norm $k-1$, both $z_n+w$ and $z_n+w+v$ belong to
$\langle T(C)\rangle$ above $p$. By the choice of $C$,
$\chi(x)=\chi(p+z_n+w)=\chi(p+z_n+w+v)=\chi(x+v)$.

\emph{The shift-colouring.}
For $a\in S(B)$ let $h(a)$ be the common value of $f(a+z)$ for
$z\in\langle T(C)\rangle$ with $a<z$.
To see that $h$ is large in $B$, take $D\le B$ and finite
$F\subseteq S(B)$. Choose $z\in\langle T(D)\rangle$ above $F$.
By largeness of $f$ choose $x\in\langle D\rangle$ above $z$ with
$(\forall a\in F)\ \chi(a+z+x)=f(a+z)=h(a)$.
Thus $z+x\in\langle D\rangle\cap X_F(h)$.
Finally, if $a\in S(B)$ and $v\in V(B)$ with $a<v$, choose
$z\in\langle T(C)\rangle$ above $v$. Since $v+z$ also belongs to
$\langle T(C)\rangle$, we have $h(a+v)=f(a+v+z)=h(a)$.
\end{proof}

\section{Baumgartner's argument}\label{sec:baumgartner}

The following analogue of Baumgartner's Lemma~2~\cite{baumgartner}
uses only the insensitivity of $\chi$.

\begin{lemma}\label{lem:pair}\leanchecked{Exact.lean\#L614}
Let $B\in\FIN_k^{[\infty]}$, let $h\colon S(B)\to r$ be a large
shift-colouring in $B$, and suppose that $\chi$ is insensitive on $B$.
Let $F\subseteq S(B)$ be finite and $P$ a tail of $B$ above $F$.
There is a finite $E\subseteq\langle P\rangle$ such that
\[
  (\forall x\in\langle P\rangle)
  [((\forall e\in E)\ e<x)\longrightarrow(\exists d\in E)\ d+x\in X_F(h)].
\]
\end{lemma}
The set $E$ is fixed before $x$ is chosen, but the choice of $d\in E$
may depend on $x$ (Figure~\ref{fig:finite-witnesses}).
\begin{figure}[!ht]
\centering
\begin{tikzpicture}[x=0.76cm,y=0.46cm,>=Stealth,font=\small]
  \draw[densely dotted,core!65,thick] (-0.2,3) -- (14.2,3);
  \node[left,font=\footnotesize,text=core!85!black] at (-0.2,3) {$k$};
  \draw[thick,->] (-0.2,0) -- (14.5,0) node[right,font=\footnotesize] {$\mathbb N$};
  \fill[black!10,draw=black!60,thick]
    (0.25,0)--(0.25,1.8)--(0.85,1.8)--(0.85,1)--(1.45,1)--(1.45,0)--cycle;
  \node at (0.85,0.5) {$a$};
  \node[above,font=\footnotesize] at (0.85,2.1) {$a\in F$};
  \draw[densely dashed,black!55] (1.85,-0.2)--(1.85,3.55);
  \fill[black!9,draw=black!55,thick]
    (2.35,0)--(2.35,1)--(2.8,1)--(2.8,3)--(3.55,3)--(3.55,0)--cycle;
  \node at (3.03,0.5) {$e_1$};
  \fill[core!27,draw=core!85!black,thick]
    (4.15,0)--(4.15,2)--(4.7,2)--(4.7,3)--(5.5,3)--(5.5,1)--(5.95,1)--(5.95,0)--cycle;
  \node[text=core!60!black] at (5.05,0.5) {$d$};
  \node at (6.6,1) {$\cdots$};
  \fill[black!9,draw=black!55,thick]
    (7.2,0)--(7.2,3)--(7.8,3)--(7.8,2)--(8.55,2)--(8.55,0)--cycle;
  \node at (7.88,0.5) {$e_s$};
  \draw[decorate,decoration={brace,amplitude=4pt},thick]
    (2.35,3.25)--node[above=4pt,font=\footnotesize] {$E\subseteq\langle P\rangle$} (8.55,3.25);
  \draw[densely dashed,black!55] (9.05,-0.2)--(9.05,3.55);
  \fill[accent!26,draw=accent!85!black,thick]
    (10.35,0)--(10.35,1)--(10.85,1)--(10.85,3)--(11.6,3)--(11.6,2)--(12.4,2)--(12.4,0)--cycle;
  \node[text=accent!65!black] at (11.4,0.5) {$x$};
  \node[above,font=\footnotesize] at (11.45,3.12) {$x\in\langle P\rangle$};
  \draw[->,thick,core!85!black] (5.05,-0.2)--(5.05,-1.05);
  \draw[->,thick,accent!85!black] (11.4,-0.2)--(11.4,-1.05);
  \draw[thick] (0,-4.35)--(14.2,-4.35);
  \fill[core!27,draw=core!85!black,thick]
    (4.15,-4.35)--(4.15,-2.35)--(4.7,-2.35)--(4.7,-1.35)--(5.5,-1.35)--(5.5,-3.35)--(5.95,-3.35)--(5.95,-4.35)--cycle;
  \node[text=core!60!black] at (5.05,-3.85) {$d$};
  \fill[accent!26,draw=accent!85!black,thick]
    (10.35,-4.35)--(10.35,-3.35)--(10.85,-3.35)--(10.85,-1.35)--(11.6,-1.35)--(11.6,-2.35)--(12.4,-2.35)--(12.4,-4.35)--cycle;
  \node[text=accent!65!black] at (11.4,-3.85) {$x$};
  \draw[decorate,decoration={brace,mirror,amplitude=4pt},thick,pad!85!black]
    (4.15,-4.55)--node[below=4pt,font=\footnotesize,text=pad!75!black]
      {$d+x\in X_F(h)$} (12.4,-4.55);
\end{tikzpicture}
\caption{Choosing $d$ from $E$ for a later $x$. Supports of members of $E$ may overlap.}
\label{fig:finite-witnesses}
\end{figure}
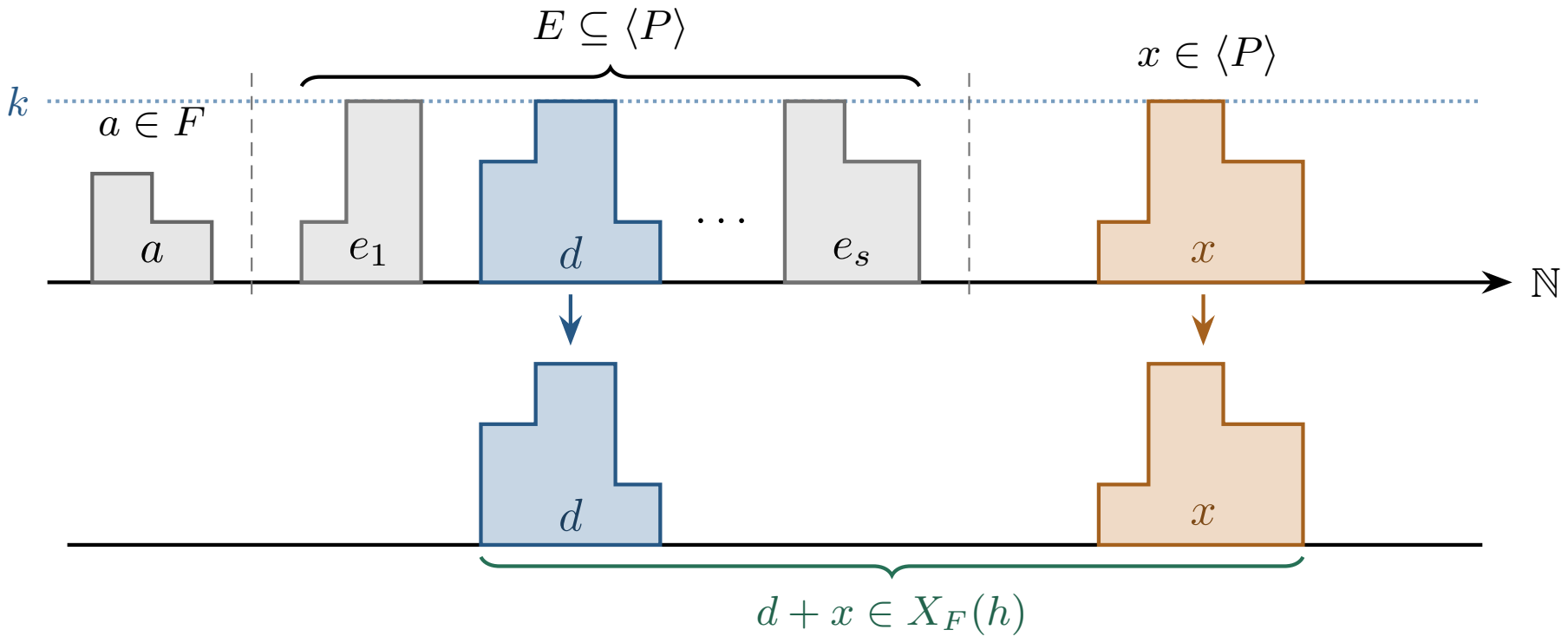

\begin{figure}[!ht]
\centering
\begin{tikzpicture}[x=0.78cm,y=0.52cm,>=Stealth,font=\small]
  \draw[densely dotted,core!70,thick] (-0.3,3.0) -- (14.8,3.0);
  \draw[dashed,pad!85!black,thick]   (-0.3,2.0) -- (14.8,2.0);
  \node[left,font=\footnotesize,text=core!85!black] at (-0.35,3.0) {$k$};
  \node[left,font=\footnotesize,text=pad!85!black]  at (-0.35,2.0) {$k{-}1$};
  \node[left,font=\footnotesize,text=black!60]      at (-0.35,0.0) {$0$};
  \draw[thick] (-0.3,0) -- (-0.3,3.55);
  \fill[black!10,draw=black!65,thick]
    (0.1,0) -- (0.1,2.0) -- (0.6,2.0) -- (0.6,1.0) -- (1.2,1.0) -- (1.2,0) -- cycle;
  \node[font=\small] at (0.65,0.48) {$a$};
  \fill[core!11,draw=core!65!black,thick]
    (1.7,0) -- (1.7,1.0) -- (2.1,1.0) -- (2.1,2.0) -- (2.7,2.0) -- (2.7,0) -- cycle;
  \fill[core!11,draw=core!65!black,thick]
    (3.0,0) -- (3.0,2.0) -- (3.6,2.0) -- (3.6,1.0) -- (4.0,1.0) -- (4.0,0) -- cycle;
  \draw[core!40,densely dotted] (2.1,2.0) rectangle (2.7,3.0);
  \draw[core!40,densely dotted] (3.0,2.0) rectangle (3.6,3.0);
  \node[above,font=\scriptsize,text=core!70!black] at (2.85,3.02) {earlier pair};
  \fill[core!28,draw=core!90!black,thick]
    (4.6,0) -- (4.6,2.0) -- (5.1,2.0) -- (5.1,3.0) -- (5.9,3.0) -- (5.9,1.0) -- (6.4,1.0) -- (6.4,0) -- cycle;
  \node[font=\small,text=core!45!black] at (5.5,0.55) {$x_{2n}$};
  \fill[accent!26,draw=accent!85!black,thick]
    (6.8,0) -- (6.8,1.0) -- (7.3,1.0) -- (7.3,3.0) -- (8.2,3.0) -- (8.2,2.0) -- (8.7,2.0) -- (8.7,0) -- cycle;
  \node[font=\small,text=accent!55!black] at (7.75,0.55) {$x_{2n+1}$};
  \draw[thick,pad!80!black,dashed] (9.1,-0.2) -- (9.1,3.45);
  \fill[pad!18,draw=pad!80!black,thick]
    (9.5,0) -- (9.5,1.0) -- (9.9,1.0) -- (9.9,2.0) -- (10.6,2.0) -- (10.6,0) -- cycle;
  \fill[pad!18,draw=pad!80!black,thick]
    (10.9,0) -- (10.9,2.0) -- (11.6,2.0) -- (11.6,1.0) -- (12.0,1.0) -- (12.0,0) -- cycle;
  \fill[pad!12,draw=pad!70!black,thick]
    (12.5,0) -- (12.5,1.0) -- (13.2,1.0) -- (13.2,0) -- cycle;
  \fill[pad!12,draw=pad!70!black,thick]
    (13.5,0) -- (13.5,1.0) -- (14.2,1.0) -- (14.2,0) -- cycle;
  \node[above,font=\scriptsize,text=pad!80!black] at (12.0,2.08)
    {reduced pairs};
  \draw[thick,->] (-0.3,0) -- (14.9,0) node[right,font=\footnotesize]{$\mathbb N$};
  \draw[decorate,decoration={brace,amplitude=5pt},thick,core!85!black]
    (4.6,3.32) -- node[above=5pt,font=\footnotesize,text=black]
    {last unreduced pair $x_{2n}+x_{2n+1}$ } (8.7,3.32);
  \draw[decorate,decoration={brace,mirror,amplitude=5pt},thick,core!85!black]
    (1.7,-0.22) -- node[below=5pt,font=\footnotesize,text=core!85!black,align=center]
    {$d \in \langle B\rangle$ ($\|d\|_\infty = k$ at $x_{2n}$)} (6.4,-0.22);
  \draw[->,thick,accent!85!black] (7.75,-1.40) -- (7.75,-0.18);
  \node[below,font=\footnotesize,text=accent!85!black,align=center] at (7.75,-1.40)
    {$d+x_{2n+1}\notin X_F(h)$};
  \draw[decorate,decoration={brace,mirror,amplitude=5pt},thick,pad!85!black]
    (9.5,-0.22) -- node[below=5pt,font=\footnotesize,text=pad!80!black,align=center]
    {$v \in \langle B\rangle_{[1,k-1]}$ (discarded)} (14.2,-0.22);
\end{tikzpicture}
\caption{Splitting the last unreduced pair in the proof of Lemma~\ref{lem:pair}.}
\label{fig:pair}
\end{figure}
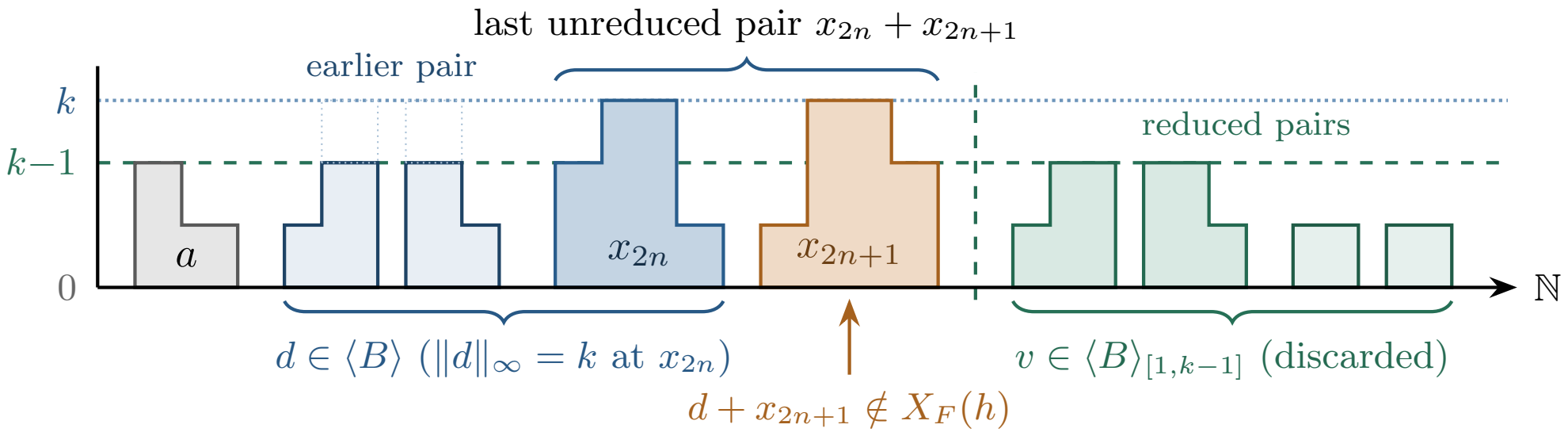

\begin{proof}
Suppose otherwise. At stage $n$ take $E=\langle(x_i)_{i<n}\rangle$
and choose $x_n\in\langle P\rangle$ above $E$ with
$(\forall d\in E)\ d+x_n\notin X_F(h)$.
This gives $x_0<x_1<\cdots$.

Put $q_n=x_{2n}+x_{2n+1}$ and $Q=(q_n)_{n\in\mathbb N}$.
Since $Q\le B$, largeness gives $y\in\langle Q\rangle\cap X_F(h)$.
Split $y$ inside its last unreduced pair $q_n$ (Figure~\ref{fig:pair}).
Then
\[
 y=d+x_{2n+1}+v,\qquad d\in\langle(x_i)_{i\le 2n}\rangle,
 \qquad v\in V(P)\cup\{0\}.
\]
Indeed, $d$ ends with $x_{2n}$ and only reduced pairs follow $q_n$.
By insensitivity of $\chi$ we may discard $v$, so
$(\forall a\in F)\ h(a)=\chi(a+y)=\chi(a+d+x_{2n+1})$.
Thus $d+x_{2n+1}\in X_F(h)$, contrary to the choice of $x_{2n+1}$.
\end{proof}

\begin{proof}[Proof of Theorem~\ref{thm:gowers}]
We induct on $k$ for all finite colourings at once. Fix $\chi\colon\FIN_k\to r$ and
$B_0\in\FIN_k^{[\infty]}$. Choose $B_1\le B_0$ and $f$ by
Lemma~\ref{lem:large-profile}. For $k>1$ apply Lemma~\ref{lem:lower}
to obtain $B\le B_1$ and a large shift-colouring $h$ in $B$ such
that both $\chi$ and $h$ are insensitive on $B$. For $k=1$ take
$B=B_1$ and $h=f|_{S(B)}$, since $V(B)=\emptyset$.

\begin{claim}\label{claim:return}\leanchecked{Exact.lean\#L630}
For each finite $F\subseteq S(B)$ there are arbitrarily
late $d\in\langle B\rangle$ with $(\forall a\in F)\ h(a+d)=h(a)$.
\end{claim}

Take a tail $P$ of $B$ above $F$ and any prescribed bound.
Choose $E$ by Lemma~\ref{lem:pair}. Since $P$ is above $F$, every
$a+e$ with $a\in F$ and $e\in E$ belongs to $S(B)$. By largeness of $h$ choose
$x\in\langle P\rangle$ above $E$ such that
$(\forall a\in F)(\forall e\in E)\ \chi(a+e+x)=h(a+e)$.
By the choice of $E$ there is $d\in E$ with $d+x\in X_F(h)$.
Hence $(\forall a\in F)\ h(a+d)=\chi(a+d+x)=h(a)$.
This finishes the proof of Claim~\ref{claim:return}.

We now make the two selections of Baumgartner~\cite[Lemma~4]{baumgartner}.\leanchecked{Exact.lean\#L461}

\emph{First selection.}
Choose successive $d_n\in\langle B\rangle$ by applying Claim~\ref{claim:return} to
$F=S((d_i)_{i<n})$. By insensitivity of $h$, the same equality
holds for every proper nonzero reduction of $d_n$, and trivially for zero.
Thus for $D=(d_n)_{n\in\mathbb N}$, removing the last summand
repeatedly gives $(\forall a\in S(D))\ h(a)=h(0)$.

\emph{Second selection.}
Since $h$ is large in $D$ by Fact~\ref{fact:large-tail}, choose
successive $y_n\in\langle D\rangle\cap X_{F_n}(h)$, where
$F_n=S((y_i)_{i<n})$. Put $Y=(y_n)_{n\in\mathbb N}$.
Split any $y\in\langle Y\rangle$ at its last unreduced term as
$y=a+y_n+v$, where $a\in F_n$ and $v\in V(B)\cup\{0\}$.
By insensitivity of $\chi$ and the two selections,
$\chi(y)=\chi(a+y_n)=h(a)=h(0)$.
\end{proof}

\begin{samepage}
\paragraph{Acknowledgements.}
The author would like to thank Stevo Todor\v{c}evi\'c for drawing his
attention to this question and for useful discussions about the proof.
Supported by Czech Science Foundation (GA\v{C}R) project
\mbox{25-15571S} and ERC Synergy grant DYNASNET 810115.\par
\end{samepage}

\begin{samepage}
\paragraph{AI assistance and formal verification.}
The original proof was obtained without AI assistance. ChatGPT 6.2
Sol and Astra assisted with writing, presentation, figures and formal
verification. The theorem and the marked statements have been verified
in Lean~4.35.0-rc3. The Lean marks link to the corresponding formal
statements. The Lean sources are included as ancillary files; the code
and verification instructions are also available at
\url{https://github.com/janhubicka/lean-gowers}.\par
\end{samepage}

\begin{samepage}
\bibliographystyle{alpha}
\bibliography{gowers}
\end{samepage}

\end{document}